\documentclass[letter,reqno]{amsart}
\usepackage{amssymb, mathtools, enumitem, hyperref, cleveref}

\everymath{\displaystyle}

\newtheorem{theorem}{Theorem}
\numberwithin{theorem}{section}
\newtheorem{proposition}[theorem]{Proposition}
\newtheorem{lemma}[theorem]{Lemma}
\newtheorem{corollary}[theorem]{Corollary}

\theoremstyle{definition}
\newtheorem{definition}[theorem]{Definition}
\newtheorem{example}[theorem]{Example}
\newtheorem{remark}[theorem]{Remark}

\crefname{question}{question}{questions}

\newcommand{\N}{\mathbb{N}}
\newcommand{\Z}{\mathbb{Z}}
\newcommand{\Q}{\mathbb{Q}}
\newcommand{\m}{\mathfrak{m}}
\newcommand{\n}{\mathfrak{n}}
\newcommand{\p}{\mathfrak{p}}
\newcommand{\q}{\mathfrak{q}}

\newcommand{\G}{\mathbb{G}}
\newcommand{\U}{\mathcal{U}}
\newcommand{\fraka}{\mathfrak{a}}
\DeclareMathOperator{\Spec}{Spec}
\DeclareMathOperator{\mSpec}{mSpec}

\DeclareMathOperator{\Min}{Min}

\DeclareMathOperator{\ord}{ord}
\DeclareMathOperator{\nil}{nil}
\DeclareMathOperator{\Jac}{Jac}

\DeclareMathOperator{\Ht}{ht}
\DeclareMathOperator{\ara}{ara}
\DeclareMathOperator{\ev}{ev}
\DeclareMathOperator{\ZZ}{\underline{\mathbb{Z}}}
\DeclareMathOperator{\cl}{cl}

\newcommand{\xtwoheadrightarrow}[2][]{%
  \xrightarrow[#1]{#2}\mathrel{\mkern-14mu}\rightarrow
}

\begin{document}
\title{Laurent series rings}
\author{Justin Chen}
\email{jchen@math.berkeley.edu}


\vspace*{-2.7cm}

\begin{abstract}
We survey ring-theoretic properties of Laurent series in one variable over an arbitrary commutative ring, by comparing -- and contrasting -- with polynomial and power series rings along the way.
The treatment is aimed to be as elementary and informative as possible.
\end{abstract}

\maketitle


Let $R$ be a commutative ring with $1 \ne 0$, and $X$ an indeterminate over $R$.
We consider the following rings obtained by adjoining $X$ to $R$ in various ways:
\begin{align*}
R[X] &:= \Bigg \{ \sum_{i=0}^d a_i X^i \mid d \in \N, a_i \in R \Bigg \}, \text{ the \emph{polynomial ring} over } R, \\
R[[X]] &:= \Bigg \{ \sum_{i \ge 0} a_i X^i \mid a_i \in R \Bigg \}, \text{ the \emph{ring of (formal) power series} over } R, \\
R((X)) &:= \Bigg \{ \sum_{i \ge N} a_i X^i \mid N \in \Z, a_i \in R \Bigg \}, \text{ the \emph{ring of Laurent series} over } R.
\end{align*}

Abstractly, $R[X]$ is the monoid ring $R[\N]$ as well as the free algebra over $R$ in one element; $R[[X]]$ is the $(X)$-adic completion of $R[X]$; and $R((X)) = R[[X]][X^{-1}]$ is the localization of $R[[X]]$ at the multiplicative set $\{ X^n \mid n \ge 0 \}$.
(There is also the ring of \emph{Laurent polynomials} $R[X, X^{-1}] = R[X][X^{-1}]$, which is the group ring $R[\Z]$.)

In $R[X]$, $X$ is a nonzerodivisor; in $R[[X]]$, $X$ is a nonzerodivisor and in the Jacobson radical; in $R((X))$, $X$ is a unit.
Accordingly, if $K$ is a field, then $K[X]$ is a PID, $K[[X]]$ is a DVR (= local PID), and $K((X))$ is again a field.
This is one way $R((X))$ can be more similar to $R$ than $R[X]$ and $R[[X]]$.

\begin{remark} \label{rem:embeddings}
There are canonical embeddings $R \hookrightarrow R[X] \hookrightarrow R[[X]] \hookrightarrow R((X))$; in particular we may view elements of $R$ as constant polynomials/series.
The map $R \hookrightarrow R[X]$ makes $R[X]$ into a free $R$-module, and $R[[X]] \hookrightarrow R((X))$ is a principal localization, hence flat; on the other hand $R[X] \hookrightarrow R[[X]]$ is not flat in general (in fact $R[X] \hookrightarrow R[[X]]$ flat is strictly stronger than $R \hookrightarrow R[[X]]$ flat \cite{MSE1}; the latter condition also holds if $R$ is coherent).
\end{remark}

There are also isomorphisms $R \cong R[X]/(X) \cong R[[X]]/(X)$ (cf. \Cref{rem:eval}), which (together with the canonical embeddings in \Cref{rem:embeddings}) allow many ring-theoretic properties to pass between $R$ and $R[X]$ or $R[[X]]$.
For instance, $R$ is a domain if and only if one (equivalently, all) of $R((X)), R[[X]], R[X]$ is a domain.

\begin{definition} \label{def:coeffs}
For $f \in R((X))$, we write $c(f)$ for the \emph{content} of $f$, i.e. the ideal in $R$ generated by all coefficients of $f$.
Given $A \subseteq R$, we denote by $A((X))$ the set of Laurent series whose coefficients all lie in $A$.
If $\fraka \subseteq R$ is an ideal, then $\fraka((X))$ is an ideal in $R((X))$, called the \emph{coefficientwise extension} of $\fraka$.
One has
\[
\fraka((X)) = \{ f \in R((X)) \mid c(f) \subseteq \fraka \} = \ker(R((X)) \xtwoheadrightarrow{\pi_\fraka} (R/\fraka)((X)))
\]
where $\pi_\fraka$ is the natural surjection given by reducing coefficients modulo $\fraka$
(thus e.g. $\fraka((X))$ is prime $\iff \fraka$ is prime).
The same holds verbatim for $\fraka[[X]]$ and $\fraka[X]$.
\end{definition}

\begin{remark} \label{rem:ext}
For an ideal $\fraka \subseteq R$, let $\fraka R((X))$ denote the (ordinary) extension of $\fraka$ in $R((X))$.
This consists of finite $R((X))$-linear combinations of elements of $\fraka$:
\[
\fraka R((X)) = \{ f \in R((X)) \mid \exists \text{ finitely generated } J \subseteq \fraka \text{ with } c(f) \subseteq J \}
\]
hence there is an inclusion $\fraka R((X)) \subseteq \fraka((X))$, which is an equality if $\fraka$ is finitely generated (but not conversely \cite{AGH}, see also \Cref{rem:topologyExt}).
The same holds verbatim for $\fraka R[[X]]$; however $\fraka R[X]$ is always equal to $\fraka[X]$ (as $c(f)$ is finitely generated for $f \in R[X]$).
Since $\fraka((X)) \cap R = \fraka$, it follows that $\fraka R((X)) \cap R = \fraka$ as well.
\end{remark}

\begin{definition} \label{def:order}
In $R[X]$ there is a notion of (maximal) \emph{degree} of a polynomial, i.e. the largest power of $X$ with nonzero coefficient, denoted by $\deg(f)$.
In $R[[X]]$ and $R((X))$ a maximal degree may not exist, but there is a notion of minimal degree, called the \emph{order} of the (Laurent) series, i.e. the smallest power of $X$ with nonzero coefficient, denoted by $\ord(f)$. 
Conventionally the degree of the zero polynomial is $-\infty$, while the order of the zero series is $+\infty$.
\end{definition}

\begin{remark} \label{rem:eval}
For any $r \in R$, there is an \emph{evaluation map} $\ev_r : R[X] \twoheadrightarrow R$, which is a surjective $R$-algebra map sending $X \mapsto r$ (by the universal property of $R[X]$ as an $R$-algebra).
Thus there is a well-defined meaning of $f(r) := \ev_r(f)$ for $f \in R[X]$.
By the division algorithm, $\ker \ev_r = (X - r)$ is always a principal ideal.

However, these evaluation maps need not extend to $R[[X]]$, and in general we cannot write $f(r)$ for $f \in R[[X]]$ (in fact, evaluation maps $R[[X]] \twoheadrightarrow R$ are closely related to $R$-algebra endomorphisms of $R[[X]]$, see \cite[Chapter 3]{Bre}).
Nevertheless, there is one evaluation map which is always defined on $R[[X]]$; namely evaluation at $0$, with kernel $(X)$.
In particular, for any power series $f \in R[[X]]$, we may write $f(0)$, which is identified with the constant term of $f$.

For Laurent series, there are in general no evaluation maps $R((X)) \to R$: e.g. if $K$ is a countable field, there are no ring homomorphisms $K((X)) \to K$ at all.
\end{remark}

\begin{remark} \label{rem:multivariate}
In the multivariate case, adjoining multiple indeterminates is the same as iterating for polynomial and power series rings, and we may write 
\[
R[X, Y] = R[X][Y] = R[Y][X], \quad R[[X, Y]] = R[[X]][[Y]] = R[[Y]][[X]].
\]
However, this fails for Laurent series: e.g. if $K$ is a field, then $K[[X,Y]][X^{-1}, Y^{-1}]$ is not even a field, while $\operatorname{Frac} K[[X, Y]]$, $K((X))((Y))$, $K((Y))((X))$ are all distinct (as subsets of $K^{\Z^2}$).
Thus we focus only on the case of a single indeterminate.
\end{remark}

\section{Zerodivisors and nilpotents}

We begin with a review of zerodivisors and nilpotents.
Every $f \in R((X))$ has a representation $f = X^{-N}g$ with $g \in R[[X]]$ and $N \in \N$ (which can be made unique by requiring $N$ minimal).
Then $f$ is a zerodivisor (resp. nilpotent) in $R((X))$ if and only if $g$ is a zerodivisor (resp. nilpotent) in $R[[X]]$, so it suffices to consider zerodivisors and nilpotents in $R[[X]]$ and $R[X]$.
As these are treated in a classic paper of Gilmer \cite{Gil}, we give only a partial summary here.

\begin{theorem} \label{thm:DM}
Let $R$ be a ring, and $f, g \in R[[X]]$ with $g \ne 0$.
\begin{enumerate}[label=\alph*)]
\item (Dedekind-Mertens) If $f, g \in R[X]$, then $c(f)^{d-1}c(fg) = c(f)^{d}c(g)$, where $d = 1 + \deg g$.
\item \cite[Theorem 2.6]{ES} If $R$ is Noetherian, then $c(f)^{d-1}c(fg) = c(f)^{d}c(g)$, where $d = \max \{ \mu(c(g)_\m) \mid \m \in \mSpec R \}$.
\end{enumerate}
\end{theorem}

An analogous statement \cite[(2.8)]{Gil} also holds on replacing content $c(\cdot)$ with the abelian group generated by the coefficients, assuming only $g \in R[X]$, with $d = $ the number of nonzero coefficients of $g$.

The Dedekind-Mertens lemma gives an elegant proof of a classic theorem of McCoy \cite{McCoy}: $f \in R[X]$ is a zerodivisor $\iff af = 0$ for some $0 \ne a \in R$.
Indeed, if $fg = 0$ with $g \ne 0$, then $c(f)^0c(g) = Rc(g) \ne 0$ while $c(fg) = 0 \implies c(f)^dc(g) = 0$ for some $d$.
Choosing the least $d > 0$ such that $c(f)^dc(g) = 0$, one has that any nonzero $a \in c(f)^{d-1}c(g)$ annihilates $c(f)$, hence $f$ as well.

A consequence of McCoy's theorem is: if $f \in R[X]$ is a zerodivisor, then $c(f) \ne R$.
In particular, if $f \in R[X]$ is a zerodivisor, then no coefficient of $f$ is a unit.
For power series, Fields \cite{Fie} gave a counterexample to this final, weakest statement; namely a monic polynomial (of degree 1) which is annihilated by a nonzero power series.
Thus a fortiori, Dedekind-Mertens cannot hold for power series in general.
By \Cref{thm:DM}(2) though, all conclusions hold if $R$ is Noetherian.
Additionally, the implication ``$f \in R[[X]]$ zerodivisor $\implies c(f) \ne R$'' does hold if $\dim R = 0$ (\cite[2.10]{Gil}, see also \Cref{thm:zerodimMaxChar}).

As with zerodivisors, nilpotents are well-behaved for polynomial rings and power series over Noetherian rings, but not in general.
A polynomial $f \in R[X]$ is nilpotent $\iff$ each coefficient is nilpotent $\iff c(f) \subseteq R$ is a nilpotent ideal.
It is convenient to introduce the following notation:

\begin{definition} \label{def:bracketPower}
Let $R$ be a ring.
For $A \subseteq R$ and $k \in \N$, denote 
\[
A^{[k]} := \{ a^k \mid a \in A \} \subseteq R
\]
the set of $k^\text{th}$ powers of elements of $A$ (which need not be an ideal, even if $A$ is an ideal).
Note that $A^{[kl]} = (A^{[k]})^{[l]}$ for $k, l \in \N$, and $\fraka^{[k]} \subseteq \fraka^k$ for an ideal $\fraka \subseteq R$.
\end{definition}

Now let $f = \sum a_i X^i \in R[[X]]$.
If $f$ is nilpotent, then $c(f) \subseteq \nil R$ consists of nilpotents.
Conversely, if $c(f)^{[k]} = 0$ for some $k \in \N$, then $f$ is nilpotent.
In particular, $c(f)$ nilpotent (as an ideal) always implies $f$ nilpotent.
If $\operatorname{char} R > 0$, then existence of $k \in \N$ such that $a_i^k = 0$ for all $i$ implies nilpotence of $f$, although this can fail in characteristic 0.
See \cite{Fie,Gil} (as well as \Cref{rem:minPrimes}) for more.

As a consequence of the above: if $R$ is Noetherian, then $\fraka \subseteq R$ is primary if and only if one (equivalently, all) of $\fraka[X], \fraka[[X]], \fraka((X))$ is primary (recall that a proper ideal is primary if and only if every zerodivisor in the quotient ring is nilpotent).

\section{Idempotents}

We next consider idempotents.
In contrast to zerodivisors and nilpotents, it is not so clear whether idempotents in $R((X))$ behave the same as idempotents in $R[[X]]$ or $R[X]$.
As it turns out, there are no new phenomena, but proving this constitutes the first novel contribution of this paper.

A classical argument shows that every idempotent of $R[[X]]$ is constant, i.e. is an idempotent of $R$: if $f = \sum_{i \ge 0} a_i X^i$ is idempotent, then $a_0^2 = a_0$ (by comparing degree $0$ coefficients of $f^2$ and $f$), and if $f \not \in R$, then choosing the least $j > 0$ such that $a_j \ne 0$ and comparing degree $j$ coefficients of $f^2$ and $f$ gives $2a_0 a_j = a_j \implies 2a_0a_j = 2a_0^2a_j = a_0a_j \implies a_0a_j = 0 \implies a_j = 0$, a contradiction.

This also implies that every idempotent of $R[X]$ is constant, e.g. by viewing $R[X] \subseteq R[[X]]$.
More generally, the same proof shows that any idempotent of an $\N$-graded ring is homogeneous of degree 0.

However, the classical argument does not naively extend to $R((X))$ in general (see \cite[Lemma 2.1]{ZZ} for a variant when $R$ is reduced).
A Laurent series $X^{-N}f \in R((X))$ (with $f \in R[[X]]$ and $N \in \N$) is idempotent if and only if
\[
f^2 = X^Nf
\]
in $R[[X]]$.
The case $N = 0$ corresponds to idempotents in $R[[X]]$, but a priori there could be additional solutions for $N > 0$.
Nevertheless, we show:

\begin{theorem} \label{thm:idempotentLS}
Let $R$ be a ring. Then every idempotent of $R((X))$ is constant.
\end{theorem}

\begin{proof}
Let $S := \Z[a_i \mid i \in \N]$ be a polynomial ring over $\Z$, and let $\widetilde{f} := \sum a_i X^i \in S[[X]]$ be the ``universal'' power series.
Fix $N \in \N$, and for all $0 \le i \le 2N$, let $c_i \in S$ be the degree $i$ coefficient of $\widetilde{f}^2 - X^N \widetilde{f}$, i.e.
\[
c_i := \left( \sum_{j=0}^{\lceil i/2 \rceil - 1} 2a_ja_{i-j} \right) + \begin{cases}
a_{i/2}^2, &\quad i \text{ even} \\
0, &\quad i \text{ odd}
\end{cases} \Bigg \} - \begin{cases}
a_{i-N}, &\quad i \ge N \\
0, &\quad i < N
\end{cases} \Bigg \}.
\]
We show that $(c_0, \ldots, c_{2N}) = (a_0, \ldots, a_{N-1}, a_N^2 - a_N)$ as ideals in $S$.
The containment $\subseteq$ is straightforward: if $i < 2N$, then $c_i \in (a_0, \ldots, a_{N-1})$, and $c_{2N} \equiv a_N^2 - a_N \pmod{(a_0, \ldots, a_{N-1})}$.

For the other containment, we may pass to $\overline{S} := S/(c_0, \ldots, c_{2N})$.
Write $J := (a_0, \ldots, a_{N-1})\overline{S}$.
Note that $a_N^2 - a_N \in J$, since $c_{2N} = 0$ in $\overline{S}$ (where by abuse of notation, we identify $a_i, c_i$ with their images in $\overline{S}$).
We will show that $J = 0$.

First, we claim that $J$ is a nilpotent ideal.
For this, pick any prime $\p$ of $\overline{S}$.
If $J \not \subseteq \p$, then there is a least index $0 \le i_0 < N$ such that $a_{i_0} \not \in \p$.
Passing to $\overline{S}/\p$, the image $\overline{f} \in (\overline{S}/\p)[[X]]$ of $\widetilde{f}$ must satisfy that $\overline{f}^2$ and $X^N \overline{f}$ agree up to degree $2N$.
However, since $\overline{S}/\p$ is a domain, the lowest degree term of $\overline{f}^2$ is $a_{i_0}^2X^{2i_0}$, while that of $X^N \overline{f}$ is $a_{i_0}X^{N+i_0}$; as $2i_0 < N + i_0$, this is a contradiction.
Therefore no such $i_0$ can exist, i.e. $J$ is contained in every prime $\p$ of $\overline{S}$.
Since $J$ is also finitely generated, it is a nilpotent ideal.

Next, we show that $J = J^2$, via exhibiting an element of $\overline{S}$ which acts invertibly on $J/J^2$.
Set
\[
b := 2a_N - 1 \in \overline{S}
\]
which satisfies $b^2 - 1 = 4(a_N^2 - a_N) \in J$, hence $(b^2 - 1)h \in J^2$ for any $h \in J$.
Therefore $b^2h \equiv h \pmod{J^2}$, i.e. $b$ acts as an involution on $J/J^2$.

Now for any $0 \le i \le N-1$, we may simplify the equation $c_{N+i} = 0$ in $\overline{S}$ modulo $J^2$, as any terms $a_ja_k$ with both $j, k < N$ vanish (note that this always applies to the single ``square'' term $a_{\frac{N+i}{2}}^2$ when $N+i$ is even).
This yields
\[
\left(2 \sum_{j=0}^i a_ja_{N+i-j} \right) - a_i \equiv 0 \pmod{J^2}
\]
and separating out the $a_i$ term (and using $b = 2a_N - 1$) gives
\begin{equation} \label{eq:1}
ba_i + 2 \sum_{j=0}^{i-1} a_ja_{N+i-j} \equiv 0 \pmod{J^2}.
\end{equation}
With this setup, we show that $a_i \in J^2$ for all $0 \le i < N$, by induction on $i$.
For $i = 0$, \ref{eq:1} becomes $ba_0 \equiv 0 \pmod{J^2}$, hence $a_0 \in J^2$.
Suppose $a_0, \ldots, a_{i-1} \in J^2$.
Then each term of the sum in \ref{eq:1} lies in $J^2$, hence $ba_i \in J^2$ as well, so $a_i \in J^2$.

Thus each generator of $J$ is in $J^2$, so $J = J^2$, and since $J$ is nilpotent, $J = 0$.
This concludes the proof that $(c_0, \ldots, c_{2N}) = (a_0, \ldots, a_{N-1}, a_N^2 - a_N)$.

Consequently, if $R$ is any ring and $X^{-N}f \in R((X))$ is idempotent (with $f \in R[[X]]$, $N \in \N$), then there is a map $S[[X]] \to R[[X]]$ sending $\widetilde{f} \mapsto f$, which factors through $S[[X]] \to \overline{S}[[X]] \to R[[X]]$.
Then all coefficients of $f$ of degree $< N$ vanish, so $X^N \mid f$, say $f = X^Ng$ (with $g \in R[[X]]$).
Therefore $(X^Ng)^2 = X^N(X^Ng) \implies g^2 = g$ is idempotent in $R[[X]]$, so the original idempotent $X^{-N}f = g \in R$ is constant.
\end{proof}

In particular, the only decompositions of $R((X))$ as a product of rings are those of the form $R((X)) = R_1((X)) \times R_2((X))$ with $R = R_1 \times R_2$.

We also mention some facts about idempotents, which will be useful shortly.
A set of idempotents $e_1, \ldots, e_m \in R$ is \emph{(pairwise) orthogonal} if $e_ie_j = 0$ for all $i \ne j$, and \emph{complete} if $\sum_{i=1}^m e_i = 1$.
Geometrically, idempotents in $R$ are in bijection with \emph{clopen} ($=$ closed and open) subsets of $\Spec R$, via $e \leftrightarrow D(e) = \Spec R \setminus V(e) := \{ \p \in \Spec R \mid e \not \in \p \}$, and in this way a complete system of orthogonal idempotents corresponds precisely to a finite partition of $\Spec R$ into (disjoint) clopen subsets.

\section{Units}

Having seen that zerodivisors, nilpotents, and even idempotents do not behave differently for Laurent series, we now turn to units.
Here we do see new behavior -- by necessity, as $X$ itself becomes a unit in $R((X))$.
However, the difference in units goes beyond just monomials in $X$, and indeed unit Laurent series are well-studied and known to have deep connections to the geometry of the coefficient ring $R$.

It is a classical fact \cite[Exercise 1.2(i)]{AM2} that a polynomial is a unit if and only if its constant term is a unit and all higher degree coefficients are nilpotent, i.e. $R[X]^\times = R^\times + X(\nil R)[X]$.
This is most easily seen by passing to $(R/\p)[X]$ for any prime $\p$ of $R$, and appealing to additivity of degrees $\deg(fg) = \deg f + \deg g$ over a domain.
In particular, $R[X]^\times = R^\times \iff R$ is reduced.

For power series, the description is even simpler, as there are no nilpotence requirements: since $X$ is in the Jacobson radical of $R[[X]]$, a power series is a unit if and only if its constant term is a unit, i.e. $R[[X]]^\times = R^\times + XR[[X]]$. 

For Laurent series: as with any localization, units may be described as the saturation of the multiplicative set being inverted.
Thus units of $R((X))$ correspond to solutions of the equation
\[
fg = X^N
\]
with $f, g \in R[[X]]$ and $N \in \N$ (the case $N = 0$ corresponding to units in $R[[X]]$).

\begin{example} \label{ex:unitsLS1}
We give examples of unit Laurent series (even Laurent polynomials) whose lowest order coefficient is not a unit.

a) If $a \in R$ satisfies $a^2 = 0$, then $(a + X)(-a + X) = X^2$, so $a + X$ is a unit in $R((X))$, with inverse $-aX^{-2} + X^{-1}$.

b) If $e \in R$ is idempotent, then $e + (1-e)X$ is a unit in $R((X))$, with inverse $e + (1-e)X^{-1}$.
\end{example}

Thus the ``unit constant term'' rule for power series cannot extend verbatim to Laurent series.
However, as we will see, there is a precise sense in which the 2 classes in \Cref{ex:unitsLS1} are the only obstructions (cf. \Cref{cor:unitsDomain}).

\begin{definition} \label{def:nu_f}
Let $R$ be a ring, and $f = \sum a_iX^i \in R((X))$.
Define a (partial) function $\nu_f : \Spec R \to \Z$ by $\nu_f(\p) := \min\{ i \in \Z : a_i \not \in \p \}$ if the minimum exists.
Note that $\nu_f(\p)$ is the order of $f$ in $(R/\p)((X))$, which is finite $\iff f \not \in \p((X))$, i.e. $\nu_f$ is defined precisely on the complement of $V(c(f))$, the Zariski-closed set defined by the content of $f$.
When $\nu_f(\p)$ is defined, one has $\ord(f) \le \nu_f(\p)$.
\end{definition}

\begin{theorem} \label{thm:unitsChar}
Let $R$ be a ring.
TFAE for $f = \sum a_iX^i \in R((X))$:
\begin{enumerate}
\item $f \in R((X))^\times$
\item $\nu_f$ is defined everywhere and locally constant
\item There is a factorization $f = (\sum_{j=1}^m e_jX^{d_j})g$, where $e_1, \ldots, e_m \in R$ form a complete system of pairwise orthogonal idempotents, $d_j \in \Z$, and $g = \sum g_iX^i \in R((X))$ satisfies $g_0 \in R^\times$ and $g_i \in \nil R$ for all $i < 0$.
\end{enumerate}
\end{theorem}

\begin{proof}
(3) $\implies$ (1): If $e_1, \ldots, e_m \in R$ are complete orthogonal idempotents, then $\sum_{j=1}^m e_j X^{d_j}$ is a unit in $R((X))$ for any $d_j \in \Z$, with inverse $\sum_{j=1}^m e_jX^{-d_j}$.
Write $g = g_{\ge 0} + g_{< 0}$, where $g_{\ge 0} \in R[[X]]$ and $g_{<0} \in R[X^{-1}]$.
If $(g_{\ge 0})_0 \in R^\times$, then $g_{\ge 0}$ is a unit, and if all coefficients of $g_{< 0}$ are nilpotent, then $g_{< 0}$ is nilpotent; so $g$ is a sum of a unit and a nilpotent, hence $g$ is a unit.

(1) $\implies$ (2): For any $\p \in \Spec R$, the image of $f$ in $(R/\p)((X))$ is still a unit, so $\nu_f(\p)$ is defined, and since $R/\p$ is a domain, $\nu_f(\p) + \nu_{f^{-1}}(\p) = \nu_1(\p) = 0$.
It follows that $\ord(f) \le \nu_f(\p) \le -\ord(f^{-1})$ for all $\p$, so the image of $\nu_f$ in $\Z$ is finite.

Now $\nu_f$ is locally constant $\iff$ each fiber $(\nu_f)^{-1}(n)$ is open, for any $n \in \Z$.
Writing $f^{-1} = \sum b_iX^i$, we claim that $(\nu_f)^{-1}(n)= D(a_n b_{-n}) = D(a_n) \cap D(b_{-n})$.
Indeed, if $\nu_f(\p) = n$, then $a_n \not \in \p$, i.e. $\p \in D(a_n)$, and similarly $\nu_{f^{-1}}(\p) = -n \implies \p \in D(b_{-n})$.
Conversely, if $\p \in D(a_n) \cap D(b_{-n})$, then $a_n \not \in \p$, so $\nu_f(\p) \le n$.
Similarly $\nu_{f^{-1}}(\p) \le -n$, so $n \le -\nu_{f^{-1}}(\p) = \nu_f(\p)$, hence $n = \nu_f(\p)$.

(2) $\implies$ (3): Since $\Spec R$ is quasicompact, any locally constant function has finite image, say $\nu_f(\Spec R) = \{ d_1, \ldots, d_m \}$.
As the fibers of $\nu_f$ form a clopen partition of $\Spec R$, there is a complete system of orthogonal idempotents $e_1, \ldots, e_m$ such that $(\nu_f)^{-1}(d_j) = D(e_j)$ for all $1 \le j \le m$, so $\Spec R = D(e_1) \sqcup \ldots \sqcup D(e_m)$.

Now set $g := (\sum_{j=1}^m e_j X^{-d_j})f$, which has $i^{\text{th}}$ coefficient $g_i = \sum_{j=1}^m e_j a_{i + d_j}$ for any $i \in \Z$.
For any $\p \in \Spec R$, there is a unique $j$ such that $\p \in D(e_j)$, and $e_{j'} \in \p$ for $j' \ne j$.
Then $g_0 \equiv e_ja_{d_j} \pmod \p$, and $e_j, a_{d_j} \not \in \p \implies g_0 \not \in \p$, while for any $i < 0$, $a_{i + d_j} \in \p \implies g_i \in \p$ (recall that $\nu_f(\p) = d_j$).
As this reasoning applies to any prime $\p$, we conclude that $g_0 \in R^\times$ and $g_i \in \nil R$ for all $i < 0$.
\end{proof}

We record some immediate consequences of \Cref{thm:unitsChar}.

\begin{corollary} \label{cor:unitsDomain}
Let $R$ be a ring with no nontrivial idempotents or nilpotents (e.g. a domain).
Then $f \in R((X))$ is a unit if and only if the lowest order coefficient of $f$ is a unit in $R$.
\end{corollary}

\begin{corollary} \label{cor:unitContent}
Let $R$ be a ring.
If $f \in R((X))^\times$ is a unit, then $c(f) = R$.
\end{corollary}

The factorization in \Cref{thm:unitsChar}(3) is also unique, and can be interpreted as a structural group-theoretic result.
Recall that (over any topological space) there is a constant sheaf $\ZZ$ whose sections $\Gamma(U, \ZZ)$ over an open set $U$ are locally constant functions $U \to \Z$, which form a group  under pointwise addition.

\begin{corollary}
Let $R$ be a ring.
Then the local order map
\begin{align*}
\nu : R((X))^\times &\to \Gamma(\Spec R, \ZZ) \\
f &\mapsto \nu_f
\end{align*}
is a split surjection of groups, so that $R((X))^\times \cong \Gamma(\Spec R, \ZZ) \times \ker \nu$.
\end{corollary}
\begin{proof}
One has $\nu_{fg} = \nu_f + \nu_g$ for $f, g \in R((X))^\times$, so $\nu$ is a group homomorphism.
The statement $\nu(R((X))^\times) \subseteq \Gamma(\Spec R, \ZZ)$ is precisely \Cref{thm:unitsChar}(1) $\implies$ (2).
Next, given $\eta \in \Gamma(\Spec R, \ZZ)$ (which has finite image) and $d \in \operatorname{im}(\eta)$, let $e_d \in R$ be the idempotent with $\eta^{-1}(d) = D(e_d)$.
Then $\eta \mapsto \sum_{d \in \operatorname{im}(\eta)} e_d X^d$ is the desired splitting of $\nu$ (e.g. to see that this is additive, note that the pairwise intersection of two clopen partitions is another clopen partition).

Notice that $\ker \nu = \{ f \in R((X))^\times \mid \nu_f \equiv 0 \}$ coincides with the set of all $g$ in \Cref{thm:unitsChar}(3), so this amounts to another proof of \Cref{thm:unitsChar}(2) $\implies$ (3).
\end{proof}


We also give the precise relation between $R((X))^\times$ and $R[[X]]^\times$, via a further factorization of $\ker \nu$.
For a ring $R$, set $U_{-}(R) := 1 + X^{-1}(\nil R)[X^{-1}] \cong R[X^{-1}]^\times/R^\times$.

\begin{proposition}[{\cite[Lemma 1.3]{Con}}] \label{prop:posNegFactorization}
Let $R$ be a ring.
Then $\ker \nu \cong R[[X]]^\times \times U_{-}(R)$ as multiplicative groups.
Consequently, $R((X))^\times/R[[X]]^\times \cong \Gamma(\Spec R, \ZZ) \times U_{-}(R)$.
\end{proposition}

One should note that the factorization of $\ker \nu$ in \Cref{prop:posNegFactorization} is \emph{not} the additive decomposition $g_{\ge 0} + g_{<0}$ in the proof of \Cref{thm:unitsChar}, i.e. the (functorial) retract $\ker \nu \twoheadrightarrow R[[X]]^\times$ is not simply truncation of negative degree terms.

For broader context: the functor $R \to R((X))^\times$ is called the (algebraic) loop group of $\G_m$, denoted $L\G_m$, and $R \to R[[X]]^\times$ is the positive loop group $L^+\G_m$;
these play a key role for the affine Grassmannian in geometric representation theory.

\section{Maximal ideals}
Having investigated various elementwise properties, we next study maximal ideals.
It is well-known that $R[X]$ has infinitely many maximal ideals (i.e. is never semilocal): indeed, for any $\m \in \mSpec R$, there are infinitely many maximal ideals of $R[X]$ containing $\m[X]$ (e.g. by applying Euclid's proof of the infinitude of primes in the Euclidean domain $(R/\m)[X]$).
In addition, the contraction of a maximal ideal in $R[X]$ need not be maximal in $R$.

\begin{proposition} \label{prop:JacobsonPoly}
Let $R$ be a ring.
Then $R$ is Jacobson if and only if $M \cap R \in \mSpec R$ for all $M \in \mSpec R[X]$.
\end{proposition}

\begin{proof}
$\Rightarrow$ is a well-known consequence of the general Nullstellensatz, see e.g. \cite[Theorem 4.19]{Eis}.
Conversely, suppose $R$ is not Jacobson.
Then there exists $\p \in \Spec R$ and $f \not \in \p$ with $f \in \m$ for all $\m \in \mSpec(R) \cap V(\p)$.
Let $M$ be any maximal ideal in $R[X]$ containing $\p[X] + (fX - 1)$, and set $\q:= M \cap R \in \Spec R$.
Then $\p \subseteq \q$ and $f \not \in \q$ (note that $R[X]/(\p[X] + (fX - 1)) \cong (R/\p)_f$), hence $\q \not \in \mSpec R$.
\end{proof}

On the other hand, maximal ideals of $R[[X]]$ are much more closely related to maximal ideals of $R$: as $X$ is in the Jacobson radical of $R[[X]]$, contraction $M \mapsto M \cap R$ gives a bijection $\mSpec R[[X]] \xrightarrow{\sim} \mSpec R$, with inverse $\m \mapsto \m[[X]] + (X)$.
In particular, $R[[X]]$ is (semi)local $\iff R$ is (semi)local.

Since every maximal ideal in $R[[X]]$ contains $X$, this does not directly reveal any information about $\mSpec R((X))$, as these correspond to (prime) ideals of $R[[X]]$ which are maximal with respect to not containing $X$.
Nonetheless, there is one obvious source of maximal ideals in $R((X))$.

\begin{proposition} \label{prop:maxLS}
Let $R$ be a ring.
If $\m \in \mSpec R$, then $\m((X)) \in \mSpec R((X))$.
\end{proposition}

\begin{proof}
By \Cref{def:coeffs}, $R((X))/\m((X)) \cong (R/\m)((X))$ is a field.
\end{proof}

In other words, there is a canonical injection $\mSpec R \hookrightarrow \mSpec R((X))$, given by $\m \mapsto \m((X))$.
It is natural to ask which maximal ideals of $R((X))$ are of this form.
Recall from \Cref{rem:eval} the evaluation map $\ev_0 : R[[X]] \twoheadrightarrow R$, $f \mapsto f(0)$, which is a retract of the canonical embedding $\iota : R \hookrightarrow R[[X]]$, i.e. $\ev_0 \circ \; \iota = \text{id}_R$.

\begin{definition} \label{def:constants}
Let $R$ be a ring. For $B \subseteq R[[X]]$, define
\[
B(0) := \ev_0(B) = \{ f(0) \mid f \in B \} \subseteq R
\]
as the set of constant terms of elements of $B$, which is an ideal in $R$ if $B$ is an ideal in $R[[X]]$.
Viewing $R \subseteq R[[X]]$ via $\iota$, there is an inclusion $B \cap R \subseteq B(0)$, so $B(0) = B \cap R \iff B(0) \subseteq B$.
For $B \subseteq R((X))$, by abuse of notation we write $B(0) := \widetilde{B}(0)$, where $\widetilde{B} := B \cap R[[X]]$.
\end{definition}


\begin{proposition} \label{prop:bijectionCriteria}
Let $R$ be a ring, and $M \in \mSpec R((X))$.
Then the following are equivalent:
\begin{enumerate}
\item $M = (M \cap R)((X))$
\item $M = \m((X))$ for some $\m \in \mSpec R$
\item $M \cap R \in \mSpec R$
\item $M(0) \subseteq M$.
\end{enumerate}
\end{proposition}

\begin{proof}
(1) $\implies$ (2): Pick $\m \in \mSpec R$ with $M \cap R \subseteq \m$.
By assumption $M = (M \cap R)((X)) \subseteq \m((X))$, so $M = \m((X))$ by maximality.

(2) $\implies$ (3): Clear.

(3) $\implies$ (4): Follows from \Cref{def:constants}, since $M$ proper $\iff M(0)$ proper.

(4) $\implies$ (1): Pick $f \in \widetilde{M}$.
By assumption $f - f(0) \in \widetilde{M}$, and since $\widetilde{M}$ is prime, $X \not \in \widetilde{M}$, and $X \mid (f - f(0))$, the ``formal derivative'' $f' := \frac{f - f(0)}{X}$ is in $\widetilde{M}$ as well.
Repeating this shows inductively that all coefficients of $f$ lie in $\widetilde{M} \cap R$.
Thus $\widetilde{M} \subseteq (\widetilde{M} \cap R)[[X]]$, and equality holds by maximality of $M$.
\end{proof}

Globally, the set of maximal ideals $\{ \m((X)) \mid \m \in \mSpec R \}$ satisfies infinite prime avoidance (cf. \cite{Ch}), and defines the Laurent series with non-unit content.

\begin{proposition} \label{prop:avoidance}
Let $R$ be a ring.
Then there is an equality
\[
\{ f \in R((X)) \mid c(f) \ne R \} = \bigcup_{\m \in \mSpec R} \m((X))
\]
and if $I \subseteq R((X))$ is an ideal such that $I \subseteq \bigcup_{\m \in \mSpec R} \m((X))$, then $I \subseteq \m((X))$ for some $\m \in \mSpec R$.
\end{proposition}
\begin{proof}
For the equality, observe that $c(f) \ne R \iff c(f) \subseteq \m$ for some $\m \in \mSpec R$ (note: this gives a direct proof of \Cref{cor:unitContent}).

Next, for $f \in R((X))$, write $f_0$ for the constant term of $f$.
We claim that for any ideal $I \subseteq R((X))$, the ideal $\textstyle c(I) := \sum_{f \in I} c(f)$ equals the set $\{ f_0 \mid f \in I \}$: indeed, if $f = \sum a_i X^i \in I$, then $(X^{-i}f)_0 = a_i$ for any $i \in \Z$.
It follows that if $c(I) = R$, then $f_0 = 1$ for some $f \in I$, hence $c(f) = R$.
Thus if $c(f) \ne R$ for all $f \in I$, then $c(I) \ne R$, hence $c(I) \subseteq \m$ for some $\m \in \mSpec R$, so $I \subseteq \m((X))$.
\end{proof}

We now tie these results into characterizations of zero-dimensionality in terms of Laurent series.
In \Cref{thm:zerodimMaxChar}, the second condition is the analogue of \Cref{prop:JacobsonPoly}, the third condition is the converse of \Cref{prop:maxLS}, and the fourth condition is the converse of \Cref{cor:unitContent}.

\begin{theorem} \label{thm:zerodimMaxChar}
Let $R$ be a ring.
Then the following are equivalent:
\begin{enumerate}
\item $\dim R = 0$
\item $M \cap R \in \mSpec R$ for all $M \in \mSpec R((X))$
\item $\mSpec R((X)) = \{ \m((X)) \mid \m \in \mSpec R \}$
\item $c(f) = R \implies f \in R((X))^\times$ for all $f \in R((X))$.
\end{enumerate}
\end{theorem}

\begin{proof}
(1) $\implies$ (2): $\dim R = 0 \iff \Spec R = \mSpec R$.

(2) $\implies$ (3): Follows from \Cref{prop:bijectionCriteria}.

(3) $\implies$ (4): By \Cref{prop:avoidance},
\begin{align*}
R((X)) \setminus R((X))^\times &= \bigcup_{M \in \mSpec R((X))} M \\
&= \bigcup_{\m \in \mSpec R} \m((X)) \\
&= \{ f \in R((X)) \mid c(f) \ne R \}.
\end{align*}

(4) $\implies$ (1): Suppose $\dim R > 0$, and choose primes $\p \subsetneq \q$ in $R$, and $a \in \q \setminus \p$.
Then $a + X \not \in R((X))^\times$ (e.g. since its image in $(R/\p)((X))$ is not a unit by \Cref{cor:unitsDomain}), but $c(a + X) = R$.
\end{proof}

The intersection of all maximal ideals also admits a coefficientwise description.
Let $\Jac R$ denote the Jacobson radical of a ring $R$.
It follows from the calculation of units in $R[X]$ that $\Jac R[X] = (\nil R)[X]$, while for power series, $\Jac R[[X]] = \Jac R + XR[[X]]$.
The case of Laurent series echoes the polynomial case:

\begin{proposition} \label{prop:JacobsonLaurent}
Let $R$ be a ring.
Then $\Jac R((X)) = (\nil R)((X))$.
\end{proposition}
\begin{proof}
If $f \in (\nil R)((X))$, then so is $gf$ for any $g \in R((X))$.
Then $1 + gf = 1 + (gf)_{\ge 0} + (gf)_{< 0}$ has unit constant term and all negative coefficients nilpotent, hence is a unit, which shows $f \in \Jac R((X))$.

Conversely, we first show that $\Jac D((X)) = 0$ for any domain $D$.
Suppose $0 \ne F = \sum a_iX^i \in \Jac D((X))$, and let $N := \ord(F)$.
Then $1 + X^{-N-1}F$ is a unit, with lowest term $a_NX^{-1}$.
By \Cref{cor:unitsDomain}, $a_N \in D^\times$ is a unit, but this in turn implies that $F$ itself is a unit in $D((X))^\times$, a contradiction.

Now pick $\p \in \Spec R$.
For the canonical surjection $\pi_\p : R((X)) \twoheadrightarrow (R/\p)((X))$, one has $\pi_\p(\Jac R((X))) \subseteq \Jac (R/\p)((X)) = 0$, so $\Jac R((X)) \subseteq \ker \pi_\p = \p((X))$.
As this works for all $\p \in \Spec R$, it follows that $\Jac R((X)) \subseteq (\nil R)((X))$.
\end{proof}

In fact, this exact result on the Jacobson radical has been extended to noncommutative skew Laurent series (\cite[Theorem 2]{Tug}; see also \cite[Lemma 2.4]{ZZ}).

\begin{corollary} \label{cor:semilocal}
Let $R$ be a ring.
Then $R((X))$ is semilocal (resp. local) if and only if $R$ is semilocal (resp. local) and $\dim R = 0$.
\end{corollary}
\begin{proof}
A ring $R$ is semilocal $\iff R/\Jac R$ is a finite product of fields, so the result follows from \Cref{thm:zerodimMaxChar}, \Cref{prop:JacobsonLaurent}, and \Cref{thm:idempotentLS}.
\end{proof}

\section{Minimal primes}
On the other side of the spectrum from maximal ideals are minimal primes.
Let $\Min R$ denote the set of minimal primes of a ring $R$.
As minimal primes always consist of zerodivisors, the canonical inclusion $\Spec R((X)) \hookrightarrow \Spec R[[X]]$ restricts to a bijection $\Min R((X)) \xrightarrow{\sim} \Min R[[X]]$.

For $R[X]$: one always has $(I \cap R)[X] \subseteq I$ for any ideal $I \subseteq R[X]$.
Using this, it is straightforward to show that $\Min R[X] = \{ \p[X] \mid \p \in \Min R \}$.

It remains to consider $\Min R[[X]]$.
The analogous statement to $R[X]$ would be $\Min R[[X]] = \{ \p[[X]] \mid \p \in \Min R \}$.
Unfortunately, this does not hold in general; indeed, $\Min R[[X]]$ can be disjoint from $\{ \p[[X]] \mid \p \in \Min R \}$ inside $\Spec R[[X]]$ (see \Cref{ex:nonSFTzerodim}).
Nonetheless, there is a clean characterization for equality.

\begin{theorem} \label{thm:minPrimes}
Let $R$ be a ring.
Then $\Min R[[X]] = \{ \p[[X]] \mid \p \in \Min R \}$ if and only if $|\Min R| < \infty$ and $\nil R[[X]] = (\nil R)[[X]]$.
\end{theorem}
\begin{proof}
$\Leftarrow$: Set $\Min R = \{ \p_1, \ldots, \p_m \}$.
Then $\p_i[[X]]$ is prime for all $i$, and 
\[
\p_1[[X]] \cap \ldots \cap \p_m[[X]] = (\nil R)[[X]] = \nil R[[X]]
\]
is contained in every minimal prime of $R[[X]]$.
Thus if $P \in \Min R[[X]]$, then (as the intersection is finite) $\p_i[[X]] \subseteq P$ for some $i$, hence $\p_i[[X]] = P$ by minimality.
Moreover, $\p_j[[X]] \subseteq \p_i[[X]] \iff i = j$, so each $\p_i[[X]] \in \Min R[[X]]$.

$\Rightarrow$: The nontrivial part is showing that $|\Min R| < \infty$, since by assumption $\nil R[[X]] = \bigcap_{P \in \Min R[[X]]} P = \bigcap_{\p \in \Min R} \p[[X]] = (\nil R)[[X]]$.
By way of contradiction, suppose $\p_1, \p_2, \ldots$ are (countably) infinitely many minimal primes of $R$.
We will exhibit a minimal prime $P$ of $R[[X]]$ such that $P \ne \p[[X]]$ for any $\p \in \Min R$.

Let $\U$ be a nonprincipal ultrafilter on $\N$.
Then the ultraproduct $\prod_{\U} (R/\p_i)[[X]]$ is a domain, so $Q := \ker \left( R[[X]] \xrightarrow{\phi} \prod_{\U} (R/\p_i)[[X]] \right)$ is prime in $R[[X]]$.
We claim that any minimal prime $P \subseteq Q$ works.

Indeed, suppose $P = \p[[X]]$ for some $\p \in \Min R$.
For each $i \in \N$, choose $a_i \in \p \setminus \p_i$ if $\p \ne \p_i$; otherwise set $a_i = 0$.
Then $f := \sum a_iX^i \in \p[[X]]$ has $\le 1$ coefficient equal to $0$.
By construction the image $\phi(f)$ in the ultraproduct is nonzero, but this contradicts $f \in \p[[X]] = P \subseteq Q$.
\end{proof}

\begin{remark} \label{rem:minPrimes}
For any ring $R$, there is an equivalence $\nil R[[X]] = (\nil R)[[X]] \iff \\ (\nil R)^{[k]} = 0 \text{ for some } k \in \N \iff (\nil R[[X]])^{[k]} = 0 \text{ for some } k \in \N$ (\cite[Corollary 2.4]{HB}).
By \Cref{prop:JacobsonLaurent}, this is also equivalent to $\nil R((X)) = \Jac R((X))$.

\end{remark}

Intuitively, the main driver behind the characterization of $\Min R[X]$ is the standard contraction-extension containment $(I \cap R)[X] \subseteq I$.
The discrepancy between ordinary and coefficientwise extensions explains why the analogous reasoning does not extend to $R[[X]]$ in general.

In \cite{AM}, an ideal in $R[[X]]$ is called \emph{nicely-contractible} if $(I \cap R)[[X]] \subseteq I$ (which is automatic if $X \in I$).
The same reasoning as in the polynomial case shows that $\Min R[[X]] = \{ \p[[X]] \mid \p \in \Min R \} \iff$ every minimal prime of $R[[X]]$ is nicely-contractible, for any ring $R$ (\cite[Corollary 3.12]{AM}).
Moreover, $R$ is Noetherian $\iff$ every ideal in $R[[X]]$ is nicely-contractible (\cite[Corollary 3.16]{AM}; this is stated for reduced $R$, but the proof does not use or need reducedness at all).

As it turns out, the condition that every prime (equivalently, radical) ideal is nicely-contractible (see \Cref{thm:SFT}(2)) is foundational for power series rings.

\begin{definition} \label{def:SFT}
An ideal $I$ is \emph{SFT} (for \emph{strong finite type}) if there exists a finitely generated ideal $J \subseteq I$ and $k \in \N$ such that $I^{[k]} \subseteq J$ (with notation as in \Cref{def:bracketPower}).
A ring $R$ is \emph{SFT} if every ideal (equivalently, prime) in $R$ is SFT.
\end{definition}

The notions of SFT ideals and rings were introduced by Arnold in \cite{Arn}.
If $I$ is finitely generated, then $I$ is SFT (by taking $J = I$, $k = 1$).
If $I$ is SFT, then $I$ is finitely generated up to radical, i.e. $\ara I < \infty$, although the converse need not hold.
In particular, if $R$ is SFT, then $\Spec R$ is a Noetherian topological space (equivalently $\ara \p < \infty$ for all $\p \in \Spec R$, see \cite[Prop. 2.1]{OP}), so $|\Min R| < \infty$.

To contrast with Noetherianity: for rings where every nonunit is nilpotent, the SFT property is equivalent to a uniform bound on (elementwise) nilpotence.

\begin{proposition} \label{prop:zeroDimLocalSFT}
Let $(R, \m)$ be a zero-dimensional local ring.
Then $R$ is SFT if and only if $\m^{[N]} = 0$ for some $N \in \N$.
\end{proposition}

\begin{proof}
If $\m^{[N]} = 0$, then any ideal $\fraka \subseteq \m$ also satisfies $\fraka^{[N]} = 0$, hence is SFT.
Conversely, if $R$ is SFT, then there exists $k \in \N$ and finitely generated $J \subseteq \m$ with $\m^{[k]} \subseteq J$.
Since $\m = \nil R$, each generator of $J$ is nilpotent, so $J$ is a nilpotent ideal, say $J^l = 0$, hence $\m^{[kl]} = (\m^{[k]})^{[l]} \subseteq J^{[l]} \subseteq J^l = 0$.
\end{proof}

As evidence that the SFT property captures fundamental information about power series, Arnold \cite[Theorem 1]{Arn} showed that $R$ is SFT $\iff \fraka[[X]] \subseteq \sqrt{\fraka R[[X]]}$ for every $R$-ideal $\fraka \iff \p[[X]] = \sqrt{\p R[[X]]}$ for every $\p \in \Spec R$.
We now give a number of reformulations of the SFT property in terms of Laurent series.

\begin{theorem} \label{thm:SFT}
Let $R$ be a ring.
Then the following are equivalent:
\begin{enumerate}
\item $R$ is SFT
\item For all $P \in \Spec R((X))$, $(P \cap R)((X)) \subseteq P$
\item For all $\p \in \Spec R$, $\p((X))$ is the unique minimal prime of $\p R((X))$
\item For all $\p \in \Spec R$, $\p((X))$ is a minimal prime of $\p R((X))$.
\end{enumerate}
\end{theorem}
\begin{proof}
(1) $\implies$ (2): Setting $\p := P \cap R$, Arnold's result gives $\p[[X]] = \sqrt{\p R[[X]]}$.
Then $P \cap R[[X]]$ is a prime of $R[[X]]$ containing $\p R[[X]]$, so $\p[[X]] \subseteq P \cap R[[X]]$, and extending to $R((X))$ gives (2).

(2) $\implies$ (3): Let $Q \in \Spec R((X))$ be any prime containing $\p R((X))$.
Then $\p = \p R((X)) \cap R \subseteq Q \cap R =: \q$, so $\p((X)) \subseteq \q((X)) \subseteq Q$ by (2), as desired.

(3) $\implies$ (4): Clear.

(4) $\implies$ (1): Suppose that $\fraka \subseteq R$ is a non-SFT ideal.
We will exhibit $\p \in \Spec R$ such that $\p[[X]]$ is not a minimal prime of $\p R[[X]]$ (thus also in $R((X))$).

Since $\fraka$ is not SFT, there exist elements $a_1, a_2, \ldots \in \fraka$ such that $a_i^i \not \in (a_1, \ldots, a_{i-1})$ for all $i \ge 1$.
Setting $\fraka_i := (a_1, \ldots, a_{i-1})$, one has $a_i^j \not \in \fraka_i$ for all $j \le i$.
Consider
\[
S := \Big( \prod R/\fraka_i \Big) / \Big( \bigoplus R/\fraka_i \Big)
\]
and set $a := \overline{(a_i + \fraka_i)} \in S$.
For all $j \ge 1$, by construction $a^j$ has almost all components nonzero, so $a^j \ne 0$ in $S$.
Thus $a$ is not nilpotent, hence there exists $\q \in \Spec S$ with $a \not \in \q$.
For the induced diagonal map $\Delta : R \to S$ given by $r \mapsto \overline{(r + \fraka_i)}$, set $\p := \Delta^{-1}(\q) \in \Spec R$, which is the desired prime.
Note that for every $i$, one has $a_i \in \fraka_k$ for all $k \gg 0$, so $a_i \in \ker \Delta \subseteq \p$.

To show $\p[[X]]$ is not a minimal prime of $\p R[[X]]$, it suffices to exhibit $f \in \p[[X]]$ such that $sf^j \not \in \p R[[X]]$ for all $s \in R[[X]] \setminus \p[[X]]$ and all $j \ge 1$ (i.e. the image of $f$ modulo $\p R[[X]]$ after localizing at $\p[[X]]$ is not nilpotent).
Define a sparse series
\[
f := \sum_{i \ge 1} a_i X^{i!} \in \p[[X]]
\]
and suppose there exist $s \not \in \p[[X]]$, $j \ge 1$ with $sf^j =: \sum g_iX^i \in \p R[[X]]$.
Writing this as a finite $R[[X]]$-linear combination of elements of $\p$, it follows that for any subsequence $g_{k_i}$ of $g_i$, $\overline{(g_{k_i} + \fraka_i)} \in \Delta(\p)S \subseteq \q$.
We will exhibit a subsequence such that $\overline{(g_{k_i} + \fraka_i)} \not \in \q$, which is the desired contradiction.

Since $s =: \sum s_iX^i \in R[[X]] \setminus \p[[X]]$, there exists $i_0 \in \N$ such that $s_{i_0} \not \in \p$.
Define the (sub)sequence $k_i := i!j + i_0$.
We claim that
\begin{equation} \label{eq:2}
g_{k_i} \equiv s_{i_0}a_i^j \pmod{\fraka_i}
\end{equation}
for all $i \gg 0$.
Indeed, if $i \gg 0$ then $(i+1)! > k_i$, so all terms of $f$ involving $a_{i'}$ for $i' > i$ have degree too large to contribute to the degree $k_i$ term of $sf^j$.
Thus modulo $\fraka_i$ (which kills all terms with $a_1, \ldots, a_{i-1}$), the only contribution to the degree $k_i$ term of $sf^j$ from $f^j$ is $(a_iX^{i!})^j$, hence $s$ contributes only $s_{i_0}X^{i_0}$ as well.

Passing to $S$, \ref{eq:2} gives an equality $\overline{(g_{k_i} + \fraka_i)} = \Delta(s_{i_0})a^j$.
Now $a^j \not \in \q$ (as $\q$ is prime), and $s_{i_0} \not \in \p \implies \Delta(s_{i_0}) \not \in \q$, so $\Delta(s_{i_0})a^j \not \in \q$, as desired.
\end{proof}

\Cref{thm:SFT} also shows that SFT rings are precisely the rings for which \Cref{prop:bijectionCriteria} extends to all primes.

\begin{corollary} \label{cor:prop44ext}
Let $R$ be a ring.
Then $R$ is SFT iff the following are equivalent for all $P \in \Spec R((X))$:
\begin{enumerate}
\item $P = (P \cap R)((X))$
\item $P = \p((X))$ for some $\p \in \Spec R$
\item $P(0) \subseteq P$
\item $P \subseteq (P \cap R)((X))$.
\end{enumerate}
\end{corollary}
\begin{proof}
For any ring, $(1) \iff (2) \implies (3) \iff (4)$ (e.g. $(3) \implies (4)$ follows from the proof of \Cref{prop:bijectionCriteria}(4) $\implies$ (1); all other implications are immediate).

We claim that ``$(4) \implies (1)$, for all $P$'' is equivalent to ``$(P \cap R)((X))$ is a minimal prime of $(P \cap R) R((X))$, for all $P$''.
Indeed, $\Leftarrow$ follows from the inclusion $(P \cap R) R((X)) \subseteq P$.
For $\Rightarrow$: if $Q \in \Spec R((X))$ with $(P \cap R) R((X)) \subseteq Q \subseteq (P \cap R)((X))$, then $Q \cap R = P \cap R$, so applying (4) $\implies$ (1) at $Q$ gives $Q = (Q \cap R)((X)) = (P \cap R)((X))$.

Finally, note that ``$(P \cap R)((X))$ is a minimal prime of $(P \cap R) R((X))$, for all $P$'' is equivalent to \Cref{thm:SFT}(4), as $\Spec R((X)) \twoheadrightarrow \Spec R$ is surjective.
\end{proof}

\section{Dimension}
It is natural to ask how $\dim R[X], \dim R[[X]], \dim R((X))$ relate to $\dim R$.
For $R[X]$, there are inequalities $1 + \dim R \le \dim R[X] \le 1 + 2 \dim R$, and Seidenberg \cite{Sei} has shown that every possibility in this range does occur (although $\dim R[X] = 1 + \dim R$ if $R$ is Noetherian).
In particular, $\dim R = 0 \iff \dim R[X] = 1$.

In contrast, the dimensions of power series rings are more complicated, and have been extensively studied.
There is still an inequality $1 + \dim R \le \dim R[[X]]$, with equality if $R$ is Noetherian, but in general $\dim R[[X]]$ is much less tightly bound to $\dim R$ than $\dim R[X]$ is.

The relation of the SFT property with dimensions of power series rings is as follows: Arnold \cite[Theorem 1]{Arn} showed that if $R$ is not SFT, then $\dim R[[X]] = \infty$, by way of constructing a countably infinite ascending chain of primes in $R[[X]]$.
This has been improved in \cite[Theorem 13]{KLPT} to a construction of an uncountably infinite ascending chain of primes in $R[[X]]$ for any non-SFT ring $R$.
In the zero-dimensional case, Arnold also showed \cite[Theorem 2]{Arn} that if $\dim R = 0$, then $\dim R[[X]] < \infty \iff \dim R[[X]] = 1$.
In general though, SFT is only necessary for $\dim R[[X]] < \infty$, not sufficient.
For instance, Coykendall \cite{Coy} has constructed a 1-dim local SFT domain $V_1$ with $\dim V_1[[X]] = \infty$ (and $V_1[[X]]$ is not SFT).

In another direction, it is not true that $\dim R[X] \le \dim R[[X]]$ in general: Arnold \cite[Section 4]{Arn2} gives an example of a domain $R$ with $\dim R = 1$, $\dim R[X] = 3$, and $\dim R[[X]] = 2$.
On the other hand, $\dim R[[X]]$ need not satisfy the ``polynomial'' upper bound even when finite, i.e. $1 + 2 \dim R < \dim R[[X]] < \infty$ is possible, as shown by Kang and Park \cite{KP}.
More recently, the values of all possible finite pairs $(\dim R, \dim R[[X]])$ have been determined \cite{TVN}.

We now consider dimensions of Laurent series rings.
A natural starting point is the decomposition $\Spec R[[X]] = D(X) \sqcup V(X)$, with $D(X) \cong \Spec R((X))$ and $V(X) \cong \Spec R$.
In this respect, there is a general chain-splitting formula.

\begin{lemma} \label{lem:chainFormula}
Let $S$ be a ring, and suppose that $x \in S$ is in every maximal (prime) ideal of $S$, but not contained in any minimal prime of $S$.
Then $\dim S = \sup_{\p \in D(x)} \{ \Ht \p + 1 + \dim S/(\p + xS) \}$.
\end{lemma}
\begin{proof}
For $\ge$: if $\p \in D(x)$, then any chain of primes descending from $\p$ can be concatenated to any chain of primes ascending from a minimal prime $\q$ of $\p + xS$, together with the additional inclusion $\p \subsetneq \q$, to give a chain of primes in $S$.

For $\le$: by hypothesis, any finite chain $\p_0 \subsetneq \ldots \subsetneq \p_n$ of primes in $S$ can be extended if necessary so that $x \not \in \p_0$ and $x \in \p_n$.
Then there exists $0 \le i < n$ such that $x \not \in \p_i$ and $x \in \p_{i+1}$, so $i \le \Ht \p_i$ and $n - (i+1) \le \dim S/(\p_i + xS)$.
\end{proof}

\begin{corollary} \label{cor:dimPS}
Let $R$ be a ring.
Then (with notation as in \Cref{def:constants})
\[
\dim R[[X]] = 1 + \sup_{P \in \Spec R((X))} \{ \Ht P + \dim R/P(0) \}.
\]
\end{corollary}
\begin{proof}
For $P \in \Spec R((X))$, $R[[X]]/(\widetilde{P} + (X)) = R[[X]]/(\widetilde{P}(0) + (X)) \cong R/\widetilde{P}(0)$, so the result follows from \Cref{lem:chainFormula} with $S = R[[X]]$, $x = X$.
\end{proof}

\begin{remark} \label{rem:maxAttainment}
In \Cref{cor:dimPS}, it is possible that the supremum is attained at some prime, but \emph{not} at any maximal ideal of $R((X))$.
Indeed, let $R$ be any Noetherian domain with $\dim R = \infty$ (e.g. Nagata's example).
For any $M \in \mSpec R((X))$, $\Ht M < \infty$ since $R((X))$ is Noetherian.
Moreover, $S := R[[X]]/\widetilde{M}$ is a Noetherian domain such that $S[X^{-1}] \cong R((X))/M$ is a field.
It follows that $\dim S \le 1$, so $\dim R/M(0) = \dim S/(X) = 0$.
Thus $\Ht M + \dim R/M(0) < \infty$ for all $M \in \mSpec R((X))$, while $P = 0$ attains $\dim R/P(0) = \dim R = \infty$.
\end{remark}

\begin{proposition} \label{prop:dimBounds}
Let $R$ be a ring.
Then the following inequalities hold:
\begin{equation*}
\dim R \le \dim R((X)) \le \dim R[[X]] - 1 \le \dim R + \max \{0, \dim R((X)) - 1\}.
\end{equation*}
In particular, $\dim R[[X]] < \infty \iff \dim R((X)) < \infty$.
\end{proposition}
\begin{proof}
For the first inequality: any chain $\p_0 \subsetneq \ldots \subsetneq \p_n$ of primes in $R$ induces a chain $\p_0((X)) \subsetneq \ldots \subsetneq \p_n((X))$ of primes in $R((X))$.
The second inequality holds since inverting an element in the Jacobson radical always drops dimension by at least $1$.
Next, \Cref{cor:dimPS} implies $\dim R[[X]] \le 1 + \dim R((X)) + \dim R$, which shows that $\dim R[[X]] < \infty \iff \dim R((X)) < \infty$.

For the third inequality, we may assume $\dim R((X)) < \infty$, so that $R$ is SFT.
We claim that if $P \in \Spec R((X))$ satisfies $\dim R/P(0) = \dim R$, then $\Ht P = 0$.
To see this, pick $Q \in \Min R((X))$ with $Q \subseteq P$, as well as $\p \in \Spec R$ with $P(0) \subseteq \p$ and $\dim R/\p = \dim R$.
Then $\p \in \Min R$, so $Q \cap R \subseteq P \cap R \subseteq P(0) \subseteq \p$ forces $Q \cap R = P \cap R = P(0) = \p$.
Thus $P(0) = Q(0) \subseteq Q \subseteq P$, so by \Cref{cor:prop44ext}, $Q = \p((X)) = P$.

This gives a dichotomy in \Cref{cor:dimPS}, i.e. whether $\dim R/P(0) = \dim R$, so
\begin{align*}
&\dim R[[X]] \le 1 + \max \{ \dim R, \dim R((X)) + \dim R - 1 \} \\
\implies &\dim R[[X]] - 1 \le \dim R + \max \{0, \dim R((X)) - 1 \}. \qedhere
\end{align*}
\end{proof}

\begin{corollary} \label{cor:dim1}
Let $R$ be a ring.
\begin{enumerate}[label=\alph*)]
\item If $\dim R = 0$, then
$
\dim R((X)) = \begin{cases} 0, \quad &R \text{ is SFT} \\
\infty, \quad &\text{ else.}
\end{cases}
$
\item If $\dim R \le 1$, then $\dim R((X)) = \dim R[[X]] - 1$.
\end{enumerate}
\end{corollary}

\begin{proof}
Suppose $\dim R = 0$.
If $P \in \Spec R((X))$, then $\p := P \cap R \in \mSpec R$, so $\p((X)) \in \mSpec R((X))$ (\Cref{prop:maxLS}).
If $R$ is SFT, then $\p((X)) = \sqrt{\p R((X))} \subseteq P$, so $P = \p((X))$ is maximal, hence $\dim R((X)) = 0$.
All other statements follow immediately from \Cref{prop:dimBounds}.
\end{proof}

\begin{remark} \label{rem:dimTriples}
It is natural to try to characterize the triples in $\overline{\N}^3 := (\N \cup \{ \infty \})^3$ of the form $(\dim R, \dim R((X)), \dim R[[X]])$ for some ring $R$.
\Cref{prop:dimBounds} gives necessary conditions on such triples, and as it turns out, these are also sufficient.
In fact, for any $(d, d_L, d_P) \in \overline{\N}^3$ satisfying $d \le d_L \le d_P - 1 \le d + \max \{ 0, d_L - 1 \}$, there exists a local SFT ring $R$ with $\dim R = d, \dim R((X)) = d_L, \dim R[[X]] = d_P$.

Such rings $R$ have been explicitly constructed as $k$-algebras over any specified field $k$, and except for $(d, d_L, d_P) = (0, \infty, \infty)$ (which in the local case is necessarily non-reduced), the $k$-algebras are also domains.
This characterization of dimension triples thus includes \cite{TVN} as a special case.
We note that the construction of \cite{TVN} does not realize $(d, d_L, d_P) = (2, 2, 4)$ (the first case not covered by \Cref{cor:dim1}). 
\end{remark}

\section{Topology}

We now discuss some aspects of the $X$-adic topology.
Recall that $R[[X]]$ is the $X$-adic completion of $R[X]$, with neighborhood basis $\{ (X^n) \mid n \ge 0 \}$ of $0$.
For an ideal $I \subseteq R[[X]]$, the ($X$-adic) closure of $I$ is
\begin{equation} \label{eq:closure}
\cl(I) := \bigcap_{n \ge 0} \Big(I + X^n R[[X]] \Big).
\end{equation}
The $X$-adic topology on $R[[X]]$ induces a topology on $R((X))$, with neighborhood basis $\{ X^n R[[X]] \mid n \ge 0 \}$ of $0$, which we also call the $X$-adic topology.
The same formula \ref{eq:closure} defines the closure of an ideal $I \subseteq R((X))$. 
Although each $I + X^n R[[X]]$ is only an $R[[X]]$-submodule of $R((X))$, the closure $\cl(I)$ is an ideal (as is true in any topological ring).

Although $R((X))$ is complete in the $X$-adic topology, a quotient by an ideal $I$ may fail to be $X$-adically separated, which is exactly when $I$ fails to be closed.
Equipping $S := R((X))/I$ with the quotient $X$-adic topology, the completion map $S \to \widehat{S}$ coincides with the canonical map $R((X))/I \twoheadrightarrow R((X))/\cl(I)$, i.e. there is a short exact sequence
\[
0 \to \cl(I)/I \to S \to \widehat{S} \to 0.
\]
Setting $U_1 := XR[[X]]$, the inclusion $1 + U_1 \subseteq R[[X]]^\times$ implies $\cl(I)/I \subseteq \Jac S$.
Via the identification $(\Jac S)/J = \Jac(S/J)$ for an ideal $J \subseteq \Jac S$, this shows that $\Jac S$ is an extension of $\Jac(\widehat{S})$ by $\ker(S \to \widehat{S})$.
In summary:



\begin{proposition} \label{prop:SES}
Let $R$ be a ring.
For any ideal $I \subseteq R((X))$, there is a short exact sequence
\begin{equation*}
0 \to \frac{\cl(I)}{I} \to \Jac \Big( \frac{R((X))}{I} \Big) \to \Jac \Big( \frac{R((X))}{\cl(I)} \Big) \to 0.
\end{equation*}
\end{proposition}


\begin{remark} \label{rem:topologyExt}
The discussion above also gives a way to interpret the difference between ordinary and coefficientwise extensions topologically.

a) If $\fraka \subseteq R$ is an ideal, then $\cl(\fraka R((X))) = \fraka((X))$.
Moreover by \Cref{prop:JacobsonLaurent} $\Jac(R((X))/\fraka((X))) \cong \Jac((R/\fraka)((X))) = (\nil(R/\fraka))((X)) \cong \sqrt{\fraka}((X))/\fraka((X))$, so in this case \Cref{prop:SES} becomes
\begin{equation} \label{eq:SES2}
0 \to \fraka((X))/\fraka R((X)) \to \Jac(R((X))/\fraka R((X))) \to \sqrt{\fraka}((X))/\fraka((X)) \to 0.
\end{equation}
 
 b) For Noetherian $R$, every ideal in $R[[X]]$ is closed (by Krull intersection).
In fact, closedness of extensions of primes already encodes Noetherianity, i.e. $R$ is Noetherian $\iff \p[[X]] = \p R[[X]]$ for all $\p \in \Spec R$ (\cite[Theorem 2.3]{AGH}).
 By \ref{eq:SES2}, this is also equivalent to $\Jac(R((X))/\p R((X))) = 0$ for all $\p \in \Spec R$, i.e. all quotients of $R((X))$ by extensions of primes are $J$-semisimple.
\end{remark}

We next consider the Jacobson property.
In contrast to $R[X]$ (which is Jacobson if and only if $R$ is) and $R[[X]]$ (which is never Jacobson), the Jacobson property on $R((X))$ is a subtle finiteness condition on $R$.

\begin{proposition} \label{prop:LaurentJacobson}
Let $R$ be a ring.
Consider the following properties:
\begin{enumerate}
\item $R$ is Noetherian
\item $R((X))$ is Jacobson
\item $\cl(P) = P$ for all $P \in \Spec R((X))$
\item $R$ is SFT.
\end{enumerate}
Then $(1) \implies (2) \implies (3) \implies (4)$.
\end{proposition}

\begin{proof}
$(1) \implies (2)$: Follows from \cite[EGA IV, Cor. 10.5.8]{G}: if $A$ is Noetherian and $f \in \Jac A$, then $A_f$ is Jacobson (take $A = R[[X]], f = X$).

$(2) \implies (3)$: Follows from \Cref{prop:SES}.

$(3) \implies (4)$: Follows from \Cref{thm:SFT} together with $(I \cap R)((X)) \subseteq \cl(I)$: for $f \in (I \cap R)((X))$ and $n \ge 0$, writing $f = f_{<n} + f_{\ge n}$ gives $f \in I + X^nR[[X]]$.
\end{proof}

\begin{corollary} \label{cor:noetherianEmbedding}
Every Noetherian ring embeds in a Noetherian Jacobson ring of the same dimension.
\end{corollary}

\begin{proof}
For $R$ Noetherian, $R((X))$ is Noetherian, Jacobson (by \Cref{prop:LaurentJacobson}), and $\dim R[[X]] = 1 + \dim R \implies \dim R = \dim R((X))$ by \Cref{prop:dimBounds}.
\end{proof}



\section{Examples}

We conclude with a series of examples, all residing in the non-Noetherian setting, which wrap up converses to various statements in the previous sections.

\begin{example} \label{ex:extPrime}
Given $\p \in \Spec R$, the extension $\p R((X))$ is prime in $R((X))$ if and only if elements of $\p((X))$ are either nonzerodivisors or 0 mod $\p R((X))$, i.e.
\[
\p R((X)) : f = \p R((X)) \quad \forall f \in \p((X)) \setminus \p R((X)).
\]
This holds vacuously when $\p R((X)) = \p((X))$, but is strictly more general.

For instance, let $R$ be a valuation ring with value group $\Q$, and valuation $v$.
Then $\Spec R = \{  0, \m \}$, where $\m := \{  r \in R \mid v(r) > 0 \}$.
For $\textstyle f = \sum a_i X^i \in R[[X]]$, define $\mu(f) := \inf \{ v(a_i) \}$.
Then $\m R[[X]] = \{ f \in R[[X]] \mid \mu(f) > 0 \}$, and it can be shown that $\mu$ is multiplicative (i.e. $\mu(fg) = \mu(f) + \mu(g)$), which immediately implies $\m R[[X]]$ is prime.
On the other hand, if $\{ a_i \} \subseteq \m$ is a sequence with $v(a_i) \to 0$, then $\textstyle \mu(\sum a_i X^i) = 0$ witnesses $\m R[[X]] \subsetneq \m[[X]]$.

In particular, ``$\p R((X))$ prime for all $\p \in \Spec R$'' is strictly weaker than ``$R$ Noetherian'' (cf. \Cref{rem:topologyExt}(b)).

Concretely, for a field $K$, one can take $S := K[x^q \mid q \in \Q_{\ge 0}]$, and $R = S_\n$, where $\n := (x^q \mid q > 0)$ is the monomial maximal ideal of $S$.
For this $R$ (with $K = \mathbb{F}_2$), Coykendall's example \cite{Coy} is exactly the ``$D+M$'' pullback $V_1 = K + \m$.
\end{example}

\begin{example} \label{ex:boundaryNonMin}
Without SFT hypotheses, the implication $\dim R/P(0) = \dim R \implies P \in \Min R((X))$ (cf. the proof of \Cref{prop:dimBounds}) can fail.

For a domain $D$, let $R \subseteq D^\N$ be the subring of eventually constant sequences.
Then $\dim R = \dim D$, since the diagonal map $D \hookrightarrow R$ is integral, as $R$ is generated over $D$ by the canonical idempotents $\{ e_i \}$ (with $i^{\text{th}}$ entry 1 and all other entries 0).
The ``eventual value'' map $R \twoheadrightarrow D$ is surjective with kernel $\p := (e_i \mid i \in \N)$, the ideal of finitely supported sequences.

It follows that $P := \p((X)) \in \Spec R((X))$ satisfies $\dim R/P(0) = \dim R/\p = \dim R$.
However, $P$ is not minimal in $R((X))$, since $P$ contains the nonzerodivisor $f := \sum e_i X^i$ (if $\pi_i : R((X)) \to D((X))$ is projection onto the $i^\text{th}$ component, then $\pi_i(f) = X^i$, so $fg = 0 \implies X^i \pi_i(g) = 0$ for all $i \implies g = 0$).
\end{example}

\begin{example} \label{ex:nonSFTzerodim}
If $(R, \m)$ is non-SFT zero-dimensional local, then $\mSpec R((X)) = \{ \m((X)) \}$ (by \Cref{thm:zerodimMaxChar}), so $\Ht \m[[X]] = \Ht \m((X)) = \dim R((X)) = \infty$.
In particular $\m[[X]]$ is not a minimal prime of $R[[X]]$, even though $\Min R = \{ \m \}$.

Explicitly (\cite[Example 3]{Arn}), take $R := K[x_n \mid n \in \N]/(x_n^d \mid n \in \N)$ for fixed $d \ge 2$ and $K$ a field of characteristic $0$.
Then $R$ has a unique prime $\m := (x_n \mid n \in \N)$.
If $f_m := \sum_{n < m} x_n \in R$, then $f_m^j = 0 \iff j > m(d-1)$.
Thus $\m^{[N]} \ne 0$ for all $N \in \N$, so by \Cref{prop:zeroDimLocalSFT}, $R$ is not SFT.
\end{example}

\begin{example} \label{ex:pointwiseSFT}
For fixed $\p \in \Spec R$, one has: $\p$ SFT $\implies \p[[X]] = \sqrt{\p R[[X]]} \implies \p[[X]] \in \Min(\p R[[X]])$ (e.g. by \cite[Lemma 4]{Arn}), and both implications are strict:

a) Let $K$ be a field, and $R := K[a_i, b \mid i \in \N]/(a_i b \mid i \in \N)$.
Let $\p := (a_i \mid i \in \N)$, so that $\Min R = \{ \p, (b) \}$.
Then $\Min R[[X]] = \{ \p[[X]], (b)[[X]] \}$ by \Cref{thm:minPrimes}, but $\sum a_iX^i \in \p[[X]] \setminus \sqrt{\p R[[X]]}$, so there exist minimal primes of $\p R[[X]]$ other than $\p[[X]]$ (which all contain $b$, hence contract to $\p + (b) \in \mSpec R$).

b) Giau and Kang \cite[Section 2]{GK} construct a $1$-dim ring $R$ with a non-SFT maximal ideal $\m$ such that $\m[[X]] = \m R[[X]] \in \Min R[[X]]$.
\end{example}


\begin{example} \label{ex:LaurentJacobson}
The implications in \Cref{prop:LaurentJacobson} are all strict.

a) Any non-Noetherian ring $R$ with a nilpotent maximal ideal has $\dim R((X)) = 0$ by \Cref{prop:zeroDimLocalSFT} and \Cref{cor:dim1}(a), so $R((X))$ is (trivially) Jacobson.

b) The rings in the construction mentioned by \Cref{rem:dimTriples}, which achieve $\dim R = 1$, $\dim R((X)) > 1$, all satisfy the property that every prime of $R((X))$ is $X$-adically closed, but $R((X))$ admits a local domain of dimension $> 0$ as a quotient, hence is not Jacobson.

c) In the language of \cite{Coy}, $X$-adic closedness (i.e. $\cl(I) = I$) is called the ``super-convergence'' property, and \cite[Theorem 4.1]{Coy} exhibits a prime $\wp$ of $V_1[[X]]$ that does not have the super-convergence property, although $V_1$ is SFT.
\end{example}



\section*{AI usage statement}
A number of results in this paper were found using ChatGPT 5.6-Sol.
GPT-6 Astra found the construction mentioned in \Cref{rem:dimTriples}.
No generative AI tools were used to draft, edit, or write any of the content of this paper -- every single character and letter was chosen and typed by the author.

\end{document}